\documentclass[12pt]{amsart}
\usepackage[T1]{fontenc}
\usepackage{lmodern}
\usepackage[margin=1in]{geometry}
\usepackage{amsmath,amssymb,amsthm,microtype}
\usepackage{needspace}
\usepackage{mathtools}
\usepackage{esint}
\usepackage{tikz}
\mathtoolsset{showonlyrefs}
\usepackage[hidelinks]{hyperref}

\hypersetup{pdftitle={Isolation of the first eigenvalue of the vectorial p-Laplacian},
 pdfauthor={Ryan Hynd and Peter Lindqvist},
 pdfsubject={Isolation on arbitrary bounded domains and higher vectorial eigenfunctions}}
\newtheorem{theorem}{Theorem}[section]
\newtheorem{lemma}[theorem]{Lemma}
\newtheorem{proposition}[theorem]{Proposition}
\newtheorem{corollary}[theorem]{Corollary}
\theoremstyle{remark}
\newtheorem{remark}[theorem]{Remark}
\newcommand{\R}{\mathbb R}
\newcommand{\U}{\mathbf u}
\newcommand{\V}{\mathbf v}

\newcommand{\cvec}{\mathbf c}
\newcommand{\evec}{\mathbf e}
\newcommand{\tvec}{\boldsymbol{\theta}}

\DeclareMathOperator{\diver}{div}
\numberwithin{equation}{section}

\title{Isolation of the first eigenvalue of the vectorial \(p\)-Laplacian}
\author{Ryan Hynd}
\address{Department of Mathematics\newline
\hspace*{\parindent}University of Pennsylvania\newline
\hspace*{\parindent}Philadelphia, Pennsylvania, USA}
\email{rhynd@math.upenn.edu}
\thanks{This work was partially supported by NSF grant DMS-2350454.}

\author{Peter Lindqvist}
\address{Department of Mathematical Sciences\newline
\hspace*{\parindent}Norwegian University of Science and Technology\newline
\hspace*{\parindent}Trondheim, Norway}
\email{peter.lindqvist@ntnu.no}
\date{}
\begin{document}

\begin{abstract}
For the vectorial \(p\)-Laplacian on a bounded domain, we prove that the
first Dirichlet eigenvalue is separated from all higher eigenvalues by
a positive gap. As a consequence, the vectorial \(p\)-Laplacian has
a well-defined second Dirichlet eigenvalue.
\end{abstract}
\maketitle

\section{The eigenvalue problem}

Assume that $\Omega\subset\R^n$ is a bounded domain,
$N\geq1$, and $1<p<\infty$. Here and throughout, a domain is a
nonempty, connected open set; no regularity of $\partial\Omega$
is assumed. We call $\Lambda\in\R$ a vectorial \emph{eigenvalue}
if there is a nonzero solution $\U=(u^1,\dots,u^N):\Omega\to\R^N$
of the Dirichlet problem
\begin{equation}\label{eq:system}
 \left\{
 \begin{aligned}
 -\diver\bigl(|D\U|^{p-2}D\U\bigr)
       &=\Lambda|\U|^{p-2}\U &&\text{in }\Omega,\\
 \U&=0 &&\text{on }\partial\Omega.
 \end{aligned}
 \right.
\end{equation}
Such a solution $\U$ is called an \emph{eigenfunction}. Here $|\U|^2=\sum_{i=1}^N(u^i)^2$, and $D\U$ is the
$N\times n$ Jacobian matrix with
\[
 |D\U|^2=\sum_{i=1}^N|\nabla u^i|^2.
\]
In components, the PDE system in \eqref{eq:system} reads
\begin{equation}\label{eq:systemwrittenout}
 -\diver\bigl(|D\U|^{p-2}\nabla u^i\bigr)
       =\Lambda|\U|^{p-2}u^i\quad\text{in }\Omega
\end{equation}
for $i=1,\dots,N$.

\par Throughout, we understand solutions of \eqref{eq:system} in
the weak sense: $\U\in W^{1,p}_0(\Omega;\R^N)$ and
\begin{equation}\label{eq:weak}
 \int_\Omega |D\U|^{p-2}D\U\cdot D\boldsymbol\psi\,dx
 =\Lambda\int_\Omega |\U|^{p-2}\U\cdot\boldsymbol\psi\,dx
\end{equation}
for every $\boldsymbol\psi=(\psi^1,\dots,\psi^N)\in W^{1,p}_0(\Omega;\R^N)$, where
\[
 D\U\cdot D\boldsymbol\psi
 =\sum_{i=1}^N\nabla u^i\cdot\nabla\psi^i.
\]
Testing with $\boldsymbol\psi=\U$ gives
\[
 \int_\Omega|D\U|^p\,dx
 =\Lambda\int_\Omega|\U|^p\,dx,
\]
so every eigenvalue is positive. We call an eigenfunction
\emph{normalized} when $\|\U\|_{L^p(\Omega)}=1$.
If $\U$ is an eigenfunction, then $tO\U$ has the same eigenvalue
for every $t\ne0$ and every orthogonal transformation $O$ of $\R^N$.
Eigenfunctions belong to $C^{1,\alpha}_{\rm loc}(\Omega;\R^N)$
by work of Uhlenbeck and Tolksdorf; see Remark~\ref{rem:regularity}.

\par The system \eqref{eq:system} is the Euler--Lagrange equation
for the Rayleigh quotient
\[
 Q(\V)=\frac{\displaystyle\int_\Omega|D\V|^p\,dx}
              {\displaystyle\int_\Omega|\V|^p\,dx},
\]
which is defined for $\V\in W^{1,p}_0(\Omega;\R^N)\setminus\{0\}$.
The critical points of $Q$ are precisely the vectorial eigenfunctions,
and the corresponding critical values are their eigenvalues.
We will use the same notation for the Rayleigh quotient in the scalar case $N=1$.

\par There are several important special cases. If $p=2$, the system
is decoupled, and each component satisfies the Helmholtz equation
\[
 -\Delta u^i=\Lambda u^i.
\]
When $n=1$, we obtain the system of ordinary differential equations
\[
 -\bigl(|\mathbf w'|^{p-2}\mathbf w'\bigr)'
       =\Lambda|\mathbf w|^{p-2}\mathbf w.
\]
In this case, every Dirichlet eigenfunction is a constant vector
multiple of a scalar eigenfunction by del Pino's result
\cite{delPino1987}; see \cite[Section~3]{HKL} for an account of his proof.

\par Finally, when $N=1$, the system reduces to the scalar problem
\[
 \left\{
 \begin{aligned}
 -\diver\bigl(|\nabla u|^{p-2}\nabla u\bigr)
       &=\lambda|u|^{p-2}u &&\text{in }\Omega,\\
 u&=0 &&\text{on }\partial\Omega.
 \end{aligned}
 \right.
\]
The first scalar eigenvalue is given by the least Rayleigh quotient
\begin{equation}\label{eq:lambdaone}
 \lambda_1=\inf\big\{Q(v):
 v\in W^{1,p}_0(\Omega)\setminus\{0\}\big\}.
\end{equation}
It is well known that there is a unique positive and normalized minimizer in $W^{1,p}_0(\Omega)$, which we will denote by
$\omega$. This function is also the only nonnegative
normalized scalar eigenfunction; see
\cite[Section~2 and Theorem~1.1]{KL}.

\par Observe that every scalar eigenvalue is also a vectorial eigenvalue:
if $w$ is a scalar eigenfunction with eigenvalue $\lambda$, then
$\U=(w,0,\dots,0)$ satisfies \eqref{eq:system} with $\Lambda=\lambda$.
Conversely, if a vectorial eigenfunction has the form $\U=\cvec w$
for a constant vector $\cvec\ne0$ and $w\in W^{1,p}_0(\Omega)$,
then $w$ is a scalar eigenfunction with the same eigenvalue. 

\par Likewise, minimizing the vectorial Rayleigh quotient gives the first vectorial
eigenvalue
\[
 \Lambda_1=\min\big\{Q(\V):
 \V\in W^{1,p}_0(\Omega;\R^N)\setminus\{0\}\big\}.
\]
In fact, $\Lambda_1=\lambda_1$, and the vectorial eigenfunctions with
eigenvalue \(\lambda_1\) are exactly \(\cvec\omega\), where
\(\cvec\in\R^N\setminus\{0\}\). This result was proved by
Brock--Man\'asevich \cite{BM}; see also
Hynd--Kawohl--Lindqvist \cite[Theorem~1.2]{HKL} for an alternative
proof.

\par Much less is known about higher vectorial eigenvalues in several
variables. Even the set of scalar eigenvalues is not fully understood when
$p\ne2$ and $n\geq2$. A central result in the scalar case is that $\lambda_1$ is
isolated; see \cite[p.~161, Remark~$2^\circ$]{L1990} and the
addendum \cite{L1992} for arbitrary bounded domains.
We extend this result to the vectorial problem.

\begin{theorem}\label{thm:isolation}
Let \(\Omega\subset\R^n\) be an arbitrary bounded domain, $N \geq 1$,
and \(1<p<\infty\). There is \(\delta>0\) such that
\eqref{eq:system} has no eigenvalue in
\((\lambda_1,\lambda_1+\delta)\).
\end{theorem}

\par Theorem~\ref{thm:isolation} concerns \emph{all eigenvalues} of the
system. The distinction between the full set of eigenvalues and those
obtained by standard minimax constructions is significant already
in the scalar problem. We note that Bobkov \cite[Theorem~1.1]{Bobkov2026} has
recently obtained examples of scalar eigenvalues outside the
Ljusternik--Schnirelman sequence on planar rectangles for \(p>2\)
sufficiently close to \(2\).

\par Our proof of isolation adapts the contradiction argument used in the scalar
case. Sections~\ref{sec:basic} and~\ref{sec:projection} provide
the boundedness, compactness, and projection results we need.
In Section~\ref{sec:isolation}, we construct scalar functions from
vectorial eigenfunctions and estimate their Rayleigh quotients.
A Sobolev inequality then gives a measure estimate which, combined
with compactness, rules out a sequence of higher eigenvalues
converging to \(\lambda_1\).

\Needspace{7\baselineskip}
It turns out that the set of vectorial eigenvalues is closed; see
Lemma~\ref{lem:closed-eigenvalue-set} below. Together with
Theorem~\ref{thm:isolation} and the existence of higher scalar
eigenvalues, this gives a second distinct vectorial eigenvalue.
We prove the following corollary at the end of Section~\ref{sec:isolation}.

\begin{corollary}\label{cor:second-eigenvalue}
The second distinct vectorial eigenvalue $\Lambda_2$ exists and is given by
\[
 \Lambda_2=\min\big\{\Lambda>\lambda_1:
                  \Lambda\text{ is a vectorial eigenvalue}\big\}.
\]
Moreover, $\lambda_1<\Lambda_2\leq\lambda_2$, where
$\lambda_2$ is the second scalar eigenvalue.
\end{corollary}

\par Higher vectorial eigenfunctions need not be constant vector
multiples of scalar functions. Such examples already occur for $p=2$:
two linearly independent scalar eigenfunctions associated with the
same eigenvalue give a vectorial eigenfunction with this property.
In Section~\ref{sec:radial}, we build on this observation by
constructing such eigenfunctions on rotationally symmetric domains
in $\R^n$, $n\geq2$, for every $1<p<\infty$.

\section{Boundedness and compactness}\label{sec:basic}

We first establish boundedness and compactness properties of eigenfunctions.
Boundedness justifies the quotient test functions in Section~\ref{sec:projection}
and provides a bounded right-hand side used for interior regularity.
The following estimate is uniform over bounded ranges of eigenvalues. Its proof
uses radial truncations in the target and an iteration.
For \(1<p<2\), weighted products involving \(|D\U|^{p-2}\) or
\(|\U|^{p-2}\) below are defined to be zero where \(D\U=0\) or
\(\U=0\), respectively; the accompanying factors vanish there
almost everywhere.

\begin{lemma}\label{lem:bounded}
Eigenfunctions of \eqref{eq:system} satisfy
\[
 \|\U\|_{L^\infty(\Omega)}
 \leq K\Lambda^\beta\|\U\|_{L^p(\Omega)},
\]
where $K>0$ and $\beta>1$ depend only on $p,n$, and $\Omega$.
\end{lemma}
\begin{proof}
Set $r=|\U|$. The Sobolev chain rule gives
$r\in W^{1,p}_0(\Omega)$ and $|\nabla r|\leq|D\U|$ almost everywhere.
Suppose $q\geq p$ and $r\in L^q(\Omega)$. For $L>0$, set
$r_L=\min\{r,L\}$. The map
\[
 z\mapsto z\min\{|z|,L\}^{q-p}
\]
is Lipschitz continuous and vanishes at zero. Thus
$\U r_L^{q-p}\in W^{1,p}_0(\Omega;\R^N)$ is an admissible test
mapping in \eqref{eq:weak}. Testing with this mapping gives
$$\int_\Omega r_L^{q-p}|D\U|^p\,dx
 +(q-p)\int_{\{0<r<L\}}r^{q-p}|D\U|^{p-2}|\nabla r|^2\,dx=\Lambda\int_\Omega r^p r_L^{q-p}\,dx
 \leq\Lambda\int_\Omega r^q\,dx.
$$

\par 
Set $w_L=r r_L^{(q-p)/p}\in W^{1,p}_0(\Omega)$ and note
\[
 |\nabla w_L|\leq\frac qp r_L^{(q-p)/p}|D\U|.
\]
Consequently,
\[
 \int_\Omega|\nabla w_L|^p\,dx
 \leq\Lambda\left(\frac qp\right)^p\int_\Omega r^q\,dx.
\]
Since $w_L^p\leq r^q$, dominated convergence implies
$w_L\to r^{q/p}$ in $L^p(\Omega)$ as $L\to\infty$.
Weak compactness and lower semicontinuity now show that
$r^{q/p}\in W^{1,p}_0(\Omega)$ and
\[
 \int_\Omega|\nabla(r^{q/p})|^p\,dx
 \leq\Lambda\left(\frac qp\right)^p\int_\Omega r^q\,dx.
\]

\par Choose $1<\chi<p/(p-1)$ sufficiently close to one that
\[
 \|v\|_{L^{p\chi}(\Omega)}^p
 \leq S\int_\Omega|\nabla v|^p\,dx,
 \qquad v\in W^{1,p}_0(\Omega),
\]
for a constant $S$ depending only on $p,n$, and $\Omega$.
Applying this inequality to $r^{q/p}$ yields
\[
 \|r\|_{L^{q\chi}(\Omega)}
 \leq\left[S\Lambda\left(\frac qp\right)^p\right]^{1/q}
       \|r\|_{L^q(\Omega)}.
\]
Starting with $q_0=p$ and using $q_j=p\chi^j$, we obtain
\[
 \|r\|_{L^{p\chi^m}(\Omega)}
 \leq(S\Lambda)^{\frac1p\sum_{j=0}^{m-1}\chi^{-j}}
      \chi^{\sum_{j=0}^{m-1}j\chi^{-j}}\|r\|_{L^p(\Omega)}.
\]
Sending $m\to\infty$ gives
\[
 \|\U\|_{L^\infty(\Omega)}
 \leq\chi^{\chi/(\chi-1)^2}
       (S\Lambda)^{\chi/[p(\chi-1)]}\|\U\|_{L^p(\Omega)}.
\]
The conclusion follows with $\beta=\chi/[p(\chi-1)]>1$.
\end{proof}

\begin{remark}\label{rem:regularity}

  The right-hand side
\(\Lambda|\U|^{p-2}\U\) of \eqref{eq:system} is bounded.
The interior regularity theorem of Tolksdorf
\cite[Section~1, p.~244]{Tolksdorf1983}, extending Uhlenbeck's work
\cite[p.~222]{Uhlenbeck1977}, therefore gives
\(\U\in C^{1,\alpha}_{\rm loc}(\Omega;\R^N)\) for some \(\alpha>0\).
\end{remark}

The next lemma gives compactness of normalized eigenfunctions when their
eigenvalues converge.

\Needspace{5\baselineskip}
\begin{lemma}\label{lem:closed-eigenvalue-set}
If normalized eigenfunctions \(\U_k\) have eigenvalues
\(\Lambda_k\to\Lambda\), then up to a subsequence
\[
 \U_k\longrightarrow\U
 \hbox{ in }W^{1,p}_0(\Omega;\R^N)
\]
for a normalized eigenfunction $\U$ with eigenvalue $\Lambda$.
In particular, the set of vectorial eigenvalues is a closed subset of
$[\lambda_1,\infty)$.
\end{lemma}
\begin{proof}
Recall
\[
 \int_\Omega|D\U_k|^p\,dx=\Lambda_k.
\]
Standard compactness theorems give a subsequence (not relabeled) which satisfies
\[
 \U_k\rightharpoonup\U\quad\text{in }W^{1,p}_0(\Omega;\R^N)\quad \text{and}\quad
 \U_k\to\U\quad\text{in }L^p(\Omega;\R^N).
\]
In particular, $\|\U\|_{L^p(\Omega)}=1$.

\par Testing the equation for $\U_k$ with $\U_k-\U$ gives
\[
 \int_\Omega|D\U_k|^{p-2}D\U_k\cdot(D\U_k-D\U)\,dx
 =\Lambda_k\int_\Omega|\U_k|^{p-2}\U_k\cdot(\U_k-\U)\,dx.
\]
By H\"older's inequality and the normalization of $\U_k$,
$$
 \left|\Lambda_k\int_\Omega
       |\U_k|^{p-2}\U_k\cdot(\U_k-\U)\,dx\right|\leq\Lambda_k\|\U_k\|_{L^p(\Omega)}^{p-1}
                 \|\U_k-\U\|_{L^p(\Omega)}=\Lambda_k\|\U_k-\U\|_{L^p(\Omega)}\longrightarrow0.
$$
Here we used that $(\Lambda_k)$ is bounded and $\U_k\to\U$ in
$L^p(\Omega;\R^N)$. This is the $o(1)$ term in the identity
\[
 \Lambda_k
 =\int_\Omega|D\U_k|^{p-2}D\U_k\cdot D\U\,dx+o(1).
\]

\par Applying H\"older's inequality once more, we obtain
\[
 \Lambda_k
 \leq\|D\U_k\|_{L^p(\Omega)}^{p-1}\|D\U\|_{L^p(\Omega)}+o(1)
 =\Lambda_k^{(p-1)/p}\|D\U\|_{L^p(\Omega)}+o(1).
\]
Letting $k\to\infty$ and using $\Lambda\geq\lambda_1>0$ gives
$\Lambda^{1/p}\leq\|D\U\|_{L^p(\Omega)}$.
The reverse inequality follows from weak lower semicontinuity.
Hence $\|D\U_k\|_{L^p(\Omega)}=\Lambda_k^{1/p}$ converges to
$\|D\U\|_{L^p(\Omega)}$.
Uniform convexity therefore gives  $\U_k\to\U$ in $W^{1,p}_0(\Omega;\R^N).$
Passing to the limit in \eqref{eq:weak} shows that $\U$ is an
eigenfunction with eigenvalue $\Lambda$.
\end{proof}

\Needspace{5\baselineskip}
\begin{corollary}\label{cor:compact}
If normalized eigenfunctions \(\U_k\) have eigenvalues
\(\Lambda_k\to\lambda_1\), then up to a subsequence
\[
 \U_k\longrightarrow \cvec\omega
 \hbox{ in }W^{1,p}_0(\Omega;\R^N)
\]
for some $|\cvec|=1$.
\end{corollary}

\section{Signed projections}
\label{sec:projection}

A projection which is positive throughout the domain forces all
components of an eigenfunction to have the same scalar profile.

\begin{lemma}\label{lem:projection}
Suppose $\U$ is an eigenfunction with eigenvalue $\Lambda$ and
$\evec\cdot\U>0$ in $\Omega$ for some fixed unit vector $\evec$.
Then $\Lambda=\lambda_1$ and $\U=\cvec\omega$.
\end{lemma}
\begin{proof}
After an orthogonal change of coordinates in $\R^N$, we may assume
$v=u^1>0$. By \eqref{eq:weak},
\begin{equation}\label{eq:weak-coordinates}
 \int_\Omega |D\U|^{p-2}\nabla u^i \cdot \nabla\psi\,dx
 =\Lambda\int_\Omega |\U|^{p-2}u^i\psi\,dx\quad i=1,\dots,N
\end{equation}
for every $\psi\in W^{1,p}_0(\Omega)$.
For \(\varepsilon>0\), the boundedness of \(\U\) and \(v\geq0\)
show that \((u^i)^2/(v+\varepsilon)\in W^{1,p}_0(\Omega)\).
Testing the equation for $u^i$ with $u^i$ and the equation for $v$
with this quotient and then subtracting, gives
\begin{equation}\label{eq:picone}
 \int_\Omega |D\U|^{p-2}\left|\nabla u^i-\frac{u^i}{v+\varepsilon}\nabla v\right|^2\,dx
 =\Lambda\int_\Omega |\U|^{p-2}(u^i)^2\frac{\varepsilon}{v+\varepsilon}\,dx.
\end{equation}

\par For fixed \(\varepsilon\), the left integrand is bounded by a constant
times $|D\U|^p$ by Lemma~\ref{lem:bounded}. The right integrand,
apart from the factor $\Lambda$, is at most $|\U|^p$ and tends
to zero. Fatou's lemma and dominated convergence imply
\(\nabla u^i=(u^i/v)\nabla v\) almost everywhere where \(D\U\ne0\); the same
identity is automatic on its zero set. The continuity of \(\U\)
and \(v>0\) give \(\min_Kv>0\) for every
nonempty compact set \(K\subset\Omega\). Since \(u^i\) is bounded,
 \(u^i/v\in W^{1,p}_{\rm loc}(\Omega)\)
with zero gradient. Connectedness
implies \(u^i=d^i v\) for constants \(d^i\). Since \(|D\U|=|\mathbf{d}||\nabla v|\), \(|\U|=|\mathbf{d}|v\), and \(d^1=1\),
cancellation of the constant factor \(|\mathbf{d}|^{p-2}\) in the equation
for $v$ shows that $v$ is a positive scalar eigenfunction.
By \cite[Theorem~1.1]{KL}, $v$ is a multiple of $\omega$ and
$\Lambda=\lambda_1$.
\end{proof}

\par An argument similar to the one used in the above proof also gives a relation between the nodal
domains of two components. A {\it nodal domain} of $u^i$ is a connected
component of $\{u^i>0\}$ or $\{u^i<0\}$.

\begin{corollary}\label{cor:nodal-domains}
Let $D$ be a nodal domain of a component $u^i$ of an eigenfunction
$\U$. If $u^j>0$ in $D$, then $u^j=c u^i$ in $D$ for some
constant $c\ne0$. In particular, if a nodal domain of one component
is contained in a nodal domain of another component, then the two
nodal domains coincide.
\end{corollary}
\begin{proof}
Changing the sign of $u^i$ if necessary, we may suppose $u^i>0$ in $D$.
The restriction of $u^i$ to $D$ belongs to $W^{1,p}_0(D)$. Likewise, $(u^i)^2/(u^j+\varepsilon)$ belongs
to $W^{1,p}_0(D)$ for each $\varepsilon>0$.
The zero extensions of these functions to $\Omega$
are admissible test functions in the equations for $u^i$ and
$u^j$, respectively.
The calculation in the proof of Lemma~\ref{lem:projection} shows that
$\nabla(u^i/u^j)=0$ in $D$. Since $D$ is connected, $u^i/u^j$
is constant.

\par Now suppose $D\subset E$, where $E$ is a nodal domain of $u^j$.
After changing the sign of $u^j$ if necessary, we apply the first assertion of this corollary to obtain
$u^j=c u^i$ in $D$. If $x\in\partial D\cap E$, then $u^i(x)=0$.
By continuity, the identity $u^j=c u^i$ extends to $x$. This implies 
$u^j(x)=0$, which is contrary to $u^j\ne0$ in $E$.
It follows that $\partial D\cap E=\varnothing$, so $D$ is both open and
closed relative to the connected set $E$. Hence $D=E$.
\end{proof}

\par We next show that a nonzero projection of an eigenfunction which is merely
nonnegative is already strictly positive. The following identity is
the first step.

\begin{lemma}\label{lem:angular-moment}
Every eigenfunction \(\U\) satisfies
\begin{equation}\label{eq:angular-moment}
 \int_{\{|\U|>0\}} |D\U|^{p-2}
 \bigl(|D\U|^2-|\nabla|\U||^2\bigr)
 \frac{\evec\cdot\U}{|\U|}\,dx=0
\end{equation}
for each \(\evec \in\R^N\).
\end{lemma}
\begin{proof}
Consider the mapping
\[
 \mathbf{F}(z)=|z|\evec-\frac{(\evec\cdot z)z}{|z|}\quad(z\ne0),
 \qquad \mathbf{F}(0)=0.
\]
It is straightforward to check that \(\mathbf{F}\) is Lipschitz continuous; this also follows from the proof of Lemma \ref{lem:extension} below. Since
\(\mathbf{F}(0)=0\), the composition \(\mathbf{F}(\U)\) belongs to
\(W^{1,p}_0(\Omega;\R^N)\) and is an admissible test mapping in
\eqref{eq:weak}.

\par Set $r=|\U|$. On $\{r>0\}$, differentiation gives
\[
 (D\U)^T\U=r\nabla r\quad\text{and}\quad
  (D\U)^T\evec=\nabla(\evec\cdot\U).
\]
The product rule therefore yields
\[
 D(\mathbf{F}(\U))
 =\evec\otimes\nabla r
  -\U\otimes\nabla\left(\frac{\evec\cdot\U}{r}\right)
  -\frac{\evec\cdot\U}{r}D\U.
\]
Here $(a\otimes b)_{ij}=a_i b_j$, so each term is an
$N\times n$ matrix. Taking its inner product with $D\U$, we find
\begin{align*}
 D\U\cdot D(\mathbf{F}(\U))
 &=\nabla r\cdot \nabla(\evec\cdot\U)
   -r\nabla r\cdot \nabla\left(\frac{\evec\cdot\U}{r}\right)
   -\frac{\evec\cdot\U}{r}|D\U|^2\\
 &=\nabla r\cdot\nabla(\evec\cdot\U)
   -\nabla r\cdot\nabla(\evec\cdot\U)
   +\frac{\evec\cdot\U}{r}|\nabla r|^2
   -\frac{\evec\cdot\U}{r}|D\U|^2\\
 &=-\frac{\evec\cdot\U}{r}
       \bigl(|D\U|^2-|\nabla r|^2\bigr).
\end{align*}
\par On \(\{r=0\}\), both \(D\U\) and \(D(\mathbf{F}(\U))\)
vanish almost everywhere.
Moreover, \(\U\cdot \mathbf{F}(\U)=0\) everywhere. Testing
\eqref{eq:weak} with \( \boldsymbol\psi = \mathbf{F}(\U)\) therefore proves
\eqref{eq:angular-moment}.
\end{proof}

\begin{proposition}\label{prop:nonnegative-projection}
Suppose \(\U\) is an eigenfunction with eigenvalue \(\Lambda\) and
\(\evec\cdot\U\geq0\) for some unit vector \(\evec\).
Then either \(\evec\cdot\U\equiv0\) or \(\Lambda=\lambda_1\) and \(\evec\cdot\U>0\) throughout \(\Omega\).
\end{proposition}
\begin{proof}
Set $v=\evec\cdot\U$, $r=|\U|$, and suppose that
$G=\{v>0\}$ is nonempty. Since $|\nabla r|\leq|D\U|$, the
integrand in \eqref{eq:angular-moment} is nonnegative. Consequently,
\[
 |D\U|^2=|\nabla r|^2
\]
in $G$.

\par Fix a connected component \(C\) of \(G\). Since \(r>0\) in \(C\), the quotient \(\U/r\in W^{1,p}_{\text{loc}}(C;\R^N)\). Differentiation gives
\[
 r^2\left|D\left(\frac{\U}{r}\right)\right|^2
 =|D\U|^2-|\nabla r|^2=0
\]
in $C$. Thus \(\U=\mathbf{d}r\) in \(C\) for a constant unit vector \(\mathbf{d}\).
Writing \(\gamma=\evec\cdot \mathbf{d}\) gives \(v=\evec\cdot \U=\gamma r.\)
It also follows that
\begin{equation}\label{eq:positive-component}
 -\diver\bigl(|\nabla v|^{p-2}\nabla v\bigr)=\Lambda v^{p-1}\ge 0
\end{equation}
in $C$. Thus $v$ is a $p$-superharmonic function.

\par We claim that $\partial C\cap\Omega=\varnothing$.
Suppose instead that \(x\in\partial C\cap\Omega\).
Choose \(y\in C\) and set \(R=\operatorname{dist}(y,\R^n\setminus C)>0\).
By choosing \(y\) sufficiently close to \(x\), we can ensure that
the closed ball of radius \(R\) centered at \(y\) is contained in \(\Omega\).
There is a point
\(z\in\partial B_R(y)\cap\partial C\), and \(v(z)=0\).
See Figure~\ref{fig:interior-ball-components}.
\begin{figure}[!htbp]
\centering
\begin{tikzpicture}[scale=0.95, line cap=round, line join=round,
                    font=\small]
  \draw[thick,fill=black!15]
    (-3.9,-1.8)
    .. controls (-4.5,-0.5) and (-4.0,2.1) .. (-2.8,2.55)
    .. controls (-1.2,3.0) and (2.8,2.9) .. (3.25,1.55)
    .. controls (3.8,0.2) and (3.3,-2.0) .. (2.1,-2.5)
    .. controls (0.3,-3.0) and (-3.0,-2.7) .. cycle;
  \node at (2.95,0.55) {$\Omega$};

  \draw[thick,fill=blue!7]
    (0.3,{-1.1*sqrt(3)})
    arc[start angle=-60,end angle=60,radius=2.2]
    .. controls (-0.7,2.4) and (-2.7,2.05) .. (-3.05,1.05)
    .. controls (-3.5,0.0) and (-2.85,-1.75) .. (-1.9,-2.0)
    .. controls (-1.0,-2.25) and (-0.2,-2.2) .. cycle;
  \node[align=center] at (-2.2,0.45) {$C$\\[3pt]$v>0$};

  \draw[thick,fill=blue!7] (2.15,1.55)
    ellipse[x radius=0.85,y radius=0.6];
  \node at (2.15,1.55) {$v>0$};

  \draw[thick,fill=white] (0,0) circle[radius=1.4];
  \node at (-0.08,0.85) {$B_R(y)$};
  \draw (0,0) -- node[pos=0.65,above] {$R$} (1.4,0);
  \fill (0,0) circle[radius=1.5pt] node[above left] {$y$};

  \fill ({-0.8+2.2*cos(20)},{2.2*sin(20)})
    circle[radius=1.8pt] node[above right] {$x$};
  \fill (1.4,0) circle[radius=1.8pt] node[below right] {$z$};
  \draw[->] (1.4,0) -- (2.05,0) node[above] {$\nu$};
\end{tikzpicture}
\caption{The interior ball in Proposition~\ref{prop:nonnegative-projection}.
Here \(x\in\partial C\cap\Omega\), \(B_R(y)\subset C\), and
\(\overline{B_R(y)}\subset\Omega\). The ball touches \(\partial C\)
at \(z\), where \(v(z)=0\).}
\label{fig:interior-ball-components}
\end{figure}
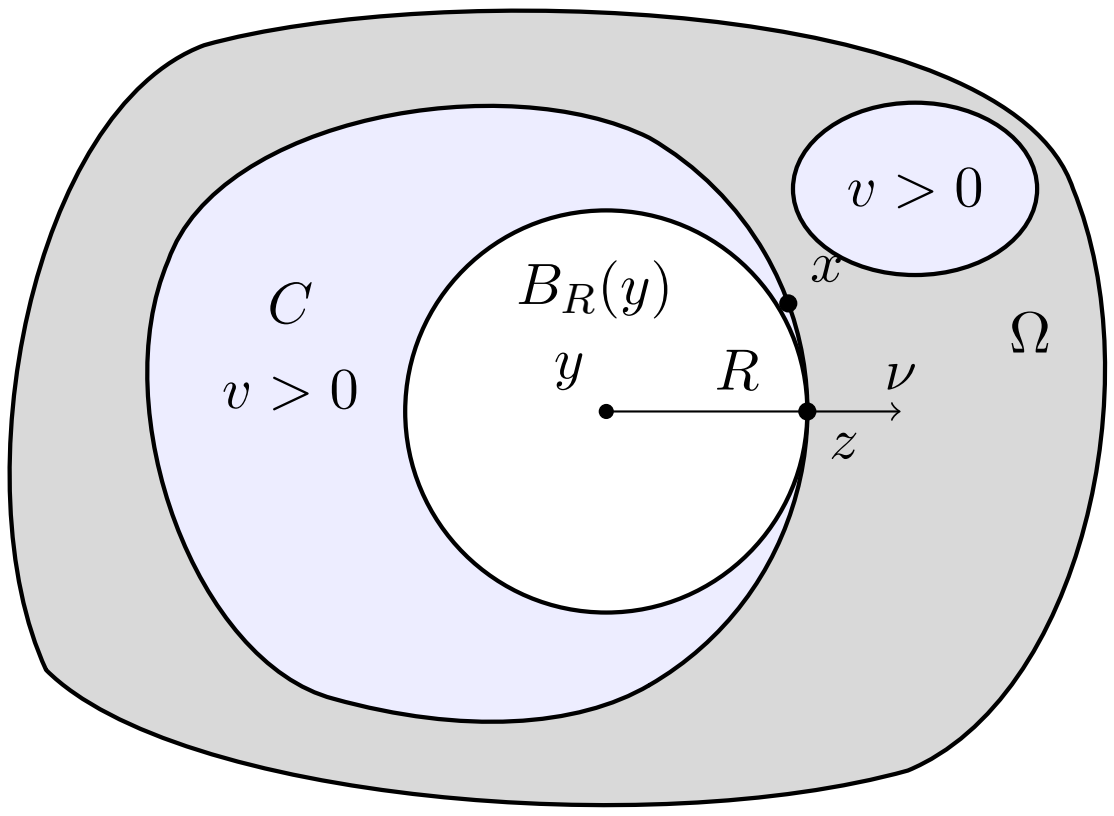
\par Since $v$ is continuously differentiable and \eqref{eq:positive-component} holds
in $B_R(y)$, the Hopf lemma of V\'azquez
\cite[Theorem~5, p.~200]{Vazquez1984} applied on this ball gives
\[
 \nabla v(z)\cdot\nu<0
\]
with $ \nu=(z-y)/R$.
However, $z$ is an interior minimum of the nonnegative function $v$. It follows that 
$\nabla v(z)=0$, which is a contradiction.

\par Thus \(C\) has no boundary point inside \(\Omega\).
Connectedness gives \(C=\Omega\), so \(v>0\) throughout
\(\Omega\). Lemma~\ref{lem:projection} now yields \(\Lambda=\lambda_1\).
\end{proof}

If $\U$ has eigenvalue $\Lambda>\lambda_1$, then each component
which is not identically zero changes sign and hence has at least
two nodal domains. This follows from the next corollary.
\begin{corollary}\label{cor:projection-signs}
If \(\U\) is an eigenfunction with \(\Lambda>\lambda_1\), then
every projection \(\evec\cdot\U\) which is not identically zero has
both a positive set and a negative set of positive measure.
\end{corollary}
\begin{proof}
Otherwise either \(\evec\cdot\U\geq0\) or \((-\evec)\cdot\U\geq0\)
almost everywhere, and Proposition~\ref{prop:nonnegative-projection}
would give \(\Lambda=\lambda_1\).
\end{proof}


\section{Isolation proof}\label{sec:isolation}

Choose a finite \(q>p\)  such that
\begin{equation}\label{eq:Sobolev-Ineq}
 \|w\|_{L^q(\Omega)}\leq S\|\nabla w\|_{L^p(\Omega)},
 \qquad w\in W^{1,p}_0(\Omega)
\end{equation}
for some $S = S(p,q,n,\Omega)$. Such a constant exists by the various Sobolev inequalities.
The following measure estimate is the
main step in the proof of isolation.

\begin{proposition}\label{prop:support}
There is a constant $c_p>0$ with the following property.
For every eigenfunction $\U\in W^{1,p}_0(\Omega;\R^N)$ with eigenvalue $\Lambda>\lambda_1$ and every unit vector $\evec\in \R^N$,
\begin{equation}\label{eq:measure}
 |E|\geq(S^pc_p\Lambda)^{-1/(1-p/q)},
\end{equation}
where
$$
E=\bigg\{x\in \Omega: |\U(x)|>0\quad\text{and}\quad \frac{\U(x)}{|\U(x)|}\cdot \evec < \frac12\bigg\}.
$$
\end{proposition}
\begin{remark}
When $N=1$, $E=\{u<0\}$ if $e=1$ and $E=\{u>0\}$ if $e=-1$.
\end{remark}

\par We first deduce isolation from this measure estimate, following
the compactness argument used in the scalar case. We then prove the estimate.
\begin{proof}[Proof of Theorem~\ref{thm:isolation}]
If isolation fails, there are eigenvalues \(\Lambda_k>\lambda_1\) with corresponding normalized
eigenfunctions \(\U_k\) such that \(\Lambda_k\downarrow\lambda_1\). By Corollary~\ref{cor:compact},
\[
 \U_k\rightarrow \evec \omega\hbox{ in }W^{1,p}_0(\Omega;\R^N)
\]
for some unit vector $\evec$ after passing to a subsequence.
Passing to a further subsequence, we may assume that
$\U_k(x)\to\evec\omega(x)$ for every $x$ in a measurable set
$A\subset\Omega$ of full measure.

\par Choose $c_p$ as in Proposition~\ref{prop:support} and set
$$
E_k=\bigg\{x\in \Omega: |\U_k(x)|>0\quad\text{and}\quad\frac{\U_k(x)}{|\U_k(x)|}\cdot \evec < \frac12\bigg\}
$$
for $k\in \mathbb{N}$.  Let $x\in A$. As
$$
\frac{\evec\omega(x)}{|\evec\omega(x)|}\cdot \evec =1> \frac12,
$$
$x\not \in E_k$ for all sufficiently large $k$.  Therefore, $\mathbf1_{E_k}(x)\to0$. Dominated convergence
then implies that $|E_k|\to0$.

\par On the other hand, \eqref{eq:measure} gives
\[
 |E_k|\geq(S^pc_p\Lambda_k)^{-1/(1-p/q)}
\]
for each $k\in  \mathbb{N}$.  The right-hand side stays bounded away from zero as $k\to\infty$,
contradicting $|E_k|\to0$. This proves isolation.
\end{proof}

\subsection{Sobolev cutoffs}
H\"older's inequality and \eqref{eq:Sobolev-Ineq} give
\begin{align*}
 \int_\Omega w^p\,dx
 &\leq |\{w>0\}|^{1-p/q}\|w\|_{L^q(\Omega)}^p\leq S^p|\{w>0\}|^{1-p/q}\int_\Omega |\nabla w|^p\,dx
\end{align*}
for each nonnegative \(w\in W^{1,p}_0(\Omega)\). To prove
Proposition~\ref{prop:support}, it therefore suffices to construct
such a function with \(w\not\equiv0\), \(\{w>0\}=E\), and
\[
 \int_\Omega |\nabla w|^p\,dx\leq c_p\Lambda\int_\Omega w^p\,dx.
\]
We will use
\[
 w=|\U|\left(\frac12-\evec\cdot\frac{\U}{|\U|}\right)_+^a
\]
with \(w=0\) when \(|\U|=0\), where \(a=2/p\) if
\(1<p\leq2\) and \(a=1\) if \(p>2\).

\par The next lemma justifies the Sobolev regularity of this cutoff.

\begin{lemma}\label{lem:extension}
Suppose $\U\in W^{1,p}_0(\Omega;\R^N)$ and $f: S^{N-1}\to\R$ is Lipschitz continuous. Then
$$
\V=
\begin{cases}
\U f\left(\displaystyle\frac{\U}{|\U|}\right), &\quad |\U|>0\\
0, &\quad |\U|=0
\end{cases}
$$
belongs to $W^{1,p}_0(\Omega;\R^N)$. In particular,
$|\V|\in W^{1,p}_0(\Omega)$. Moreover, there is a constant $C$ such that
$$
|D\V|\le C|D\U|\quad\text{almost everywhere in }\Omega.
$$
\end{lemma}
\begin{proof}
Note that $\V=\mathbf{F}(\U)$, where
$$
\mathbf{F}(z)=
\begin{cases}
zf\left(\displaystyle\frac{z}{|z|}\right), &\quad |z|>0\\
0, &\quad z=0.
\end{cases}
$$
It suffices to show that $\mathbf{F}:\R^N\to \R^N$ is Lipschitz continuous.

\par Set
$M=\|f\|_{L^\infty(S^{N-1})}$ and
$L=\operatorname{Lip}(f)$. For nonzero $z,y\in\mathbb R^N$,
\[
|y|\left|\frac{z}{|z|}-\frac{y}{|y|}\right|
=\left|\frac{|y|}{|z|}z-y\right|
\leq \bigl||y|-|z|\bigr|+|z-y|
\leq 2|z-y|.
\]
Consequently,
\begin{align*}
|\mathbf{F}(z)- \mathbf{F}(y)|
&\leq |z-y|\left|f\left(\frac{z}{|z|}\right)\right|
 +|y|\left|f\left(\frac{z}{|z|}\right)
             -f\left(\frac{y}{|y|}\right)\right|\\
&\leq M|z-y|
 +L|y|\left|\frac{z}{|z|}-\frac{y}{|y|}\right|\\
&\leq (M+2L)|z-y|.
\end{align*}
If one of the vectors is zero, the same bound follows from
$| \mathbf{F} (z)|\leq M|z|$. Thus $\mathbf{F}$ is Lipschitz continuous.

\par If \( \mathbf{F} \) is smooth, approximation of \(\U\) by compactly
supported smooth maps  gives
\( \mathbf{F}(\U)\in W^{1,p}_0(\Omega;\R^N)\), since  \( \mathbf{F} (0)=0\). By the  chain rule
\[
 D\V=D \mathbf{F}(\U)D\U
\]
almost everywhere. The operator norm of $D\mathbf{F}$ is bounded by the Lipschitz constant
$C=M+2L$. Thus,
$$
|D\V|\le C|D\U|
$$
almost everywhere.

\par In the general case,  we use the convolution
\[
 \mathbf{F}^{\epsilon}\,=\,(\rho_\epsilon*\mathbf{F})-(\rho_\epsilon* \mathbf{F})(0),
\]
where $\rho_\epsilon$ is a standard mollifier on $\R^N$.
Then $ \mathbf{F}^\epsilon(0)=0$, $\mathbf{F}^\epsilon\to \mathbf{F} $ uniformly as $\epsilon\to0$, and $\text{Lip}( \mathbf{F}^\epsilon)\le C$.
It follows that $\V^\epsilon=  \mathbf{F}^\epsilon(\U)\in W^{1,p}_0(\Omega;\R^N)$,
$\V^\epsilon\to  \mathbf{F}(\U)=\V$ in $L^p(\Omega;\R^N)$, and
$|D\V^\epsilon|\leq C|D\U|$ almost everywhere.
We also have
$\V^{\epsilon}\rightharpoonup\V$ in $W^{1,p}_0(\Omega;\R^N)$.
By weak lower semicontinuity,
\[
 \int_B|D\V|^p\,dx
 \leq\liminf_{\epsilon\to 0}\int_B|D\V^{\epsilon}|^p\,dx
 \leq C^p\int_B|D\U|^p\,dx
\]
for every measurable $B\subset\Omega$. Consequently, $|D\V|\leq C|D\U|$ almost everywhere in $\Omega$.
\end{proof}

\subsection{Angular cutoff inequality}
 We  fix an eigenfunction $\U$ with eigenvalue $\Lambda>\lambda_1$ and a unit vector $\evec$.  We may write
$\U=r\tvec$ where $ r=|\U|$ and
\begin{equation}
\tvec=\frac{\U}{r}\;\hbox{\,on\, }\{r>0\}.
\end{equation}
Recall that $r\in W^{1,p}_0(\Omega)$. Since $\U$ is continuously
differentiable, $\{r>0\}$ is open and
$\tvec\in W^{1,p}_{\rm loc}(\{r>0\};\R^N)$.

\par On $\{r>0\}$,
\begin{equation}
 D\U=\tvec\otimes \nabla r+rD\tvec.
\end{equation}
Since $|\tvec|=1$, we have $(D\tvec)^T\tvec=0$.
In particular, the cross term vanishes:
\[
 (\tvec\otimes\nabla r)\cdot D\tvec
 =\nabla r\cdot(D\tvec)^T\tvec=0.
\]
We therefore obtain
\begin{equation}\label{eq:polar}
 |D\U|^2=|\nabla r|^2+r^2|D\tvec|^2
\end{equation}
on $\{r>0\}$.

\par All expressions below involving \(\tvec\) or \(D\tvec\) in
integrals over \(\Omega\) are understood to be zero on \(\{r=0\}\).
When \(p<2\), products involving \(|D\U|^{p-2}\) are defined to be
zero on \(\{D\U=0\}\). For example, by \eqref{eq:polar}
\[
 0\leq |D\U|^{p-2}r^2|D\tvec|^2\leq |D\U|^p,
\]
so we can set $|D\U|^{p-2}r^2|D\tvec|^2$ equal to zero on $\{D\U=0\}$.

\par  Lemma~\ref{lem:angular-moment} can be written as
\begin{equation}\label{eq:moment}
  \int_\Omega |D\U|^{p-2}r^2|D\tvec|^2(\evec\cdot\tvec)\,dx=0
\end{equation}
with the aid of \eqref{eq:polar}.
 We will use this identity to verify the following estimate for every $1<p<\infty$.
\begin{lemma}\label{lem:cap-est-prop}
Let $k\ge 0$ and set $g=(k-\evec\cdot\tvec)_+$ on $\{r>0\}$. Then $rg\in W^{1,p}_0(\Omega)$ and
\begin{equation}\label{eq:cap-est}
 \int_\Omega |D\U|^{p-2}|\nabla(rg)|^2\,dx
 +k^2\int_\Omega |D\U|^{p-2}r^2|D\tvec|^2\,dx
 \leq\Lambda\int_\Omega r^pg^2\,dx.
\end{equation}
\end{lemma}
\begin{proof}
Using Lemma~\ref{lem:extension}, we find
\[
 \V=g\,(k\U-r\evec)=k\U g-\evec(rg)\in W^{1,p}_0(\Omega;\R^N).
\]
Note that on $\{r>0,\ g>0\}$,
$$
rg=kr-\evec\cdot\U \quad\text{and}\quad \nabla(\evec\cdot\U)=k\nabla r-\nabla(rg).
$$

It follows that
\begin{align*}
 D\U\cdot D\V&=D\U\cdot \bigl(kgD\U+k\U\otimes \nabla g - \evec\otimes \nabla(rg) \bigr)\\
 &=kg|D\U|^2+kr\nabla r\cdot \nabla g
   -\nabla(\evec\cdot\U)\cdot \nabla(rg)\\
    &=kg|D\U|^2+kr\nabla r\cdot \nabla g
   -(k\nabla r-\nabla(rg))\cdot \nabla(rg)\\
 &=kg|D\U|^2+k\nabla r\cdot\bigl(r\nabla g-\nabla(rg)\bigr)+|\nabla(rg)|^2\\
 &=kg\bigl(|D\U|^2-|\nabla r|^2\bigr)+|\nabla(rg)|^2\\
 &=kr^2g|D\tvec|^2+|\nabla(rg)|^2
\end{align*}
where \eqref{eq:polar} was used for the last equality.
We also have
$$
\U\cdot\V=gr^2(k-\evec\cdot\tvec)=r^2g^2
$$
on $\{r>0,\ g>0\}$. In fact, these identities hold almost everywhere in $\Omega$. Indeed, on $\{r>0,\ g=0\}$,
$\nabla g$, $\nabla(rg)$, and $D\V$ vanish almost everywhere. On $\{r=0\}$,
$D\U$, $\nabla(rg)$, and $D\V$ vanish almost everywhere.

\par Testing the equation \eqref{eq:weak} with \(\V\) gives the identity
\begin{equation}\label{eq:cap-identity}
 \int_\Omega |D\U|^{p-2}|\nabla(rg)|^2\,dx
 +k\int_\Omega |D\U|^{p-2}r^2g|D\tvec|^2\,dx
 =\Lambda\int_\Omega r^pg^2\,dx.
\end{equation}
Finally, since $g\geq k-\evec\cdot\tvec$, \eqref{eq:moment} implies
\begin{align*}
 \int_\Omega |D\U|^{p-2}r^2g|D\tvec|^2\,dx
 &\geq k\int_\Omega |D\U|^{p-2}r^2|D\tvec|^2\,dx
 -\int_\Omega |D\U|^{p-2}r^2|D\tvec|^2(\evec\cdot\tvec)\,dx\\
 &=k\int_\Omega |D\U|^{p-2}r^2|D\tvec|^2\,dx.
\end{align*}
Together with \eqref{eq:cap-identity}, this proves \eqref{eq:cap-est}.
\end{proof}

\subsection{Scalar construction for \texorpdfstring{$1<p\le 2$}{1 < p <= 2}}\label{sec:sub}
We will employ the power $2/p$ of the cutoff.
\begin{proposition}\label{prop:sub}
Let $1<p\leq2$ and define
\[
 w=r\left(\frac12-\evec\cdot\tvec\right)_+^{2/p}
 \quad\hbox{on }\{r>0\},
\]
with $w=0$ on $\{r=0\}$. Then $w\in W^{1,p}_0(\Omega)$ and
\begin{equation}\label{eq:subenergy}
  \int_\Omega |\nabla w|^p\,dx\leq c_p\Lambda\int_\Omega w^p\,dx,
\end{equation}
where $c_p=200$.
\end{proposition}
\begin{proof}
Set
\[
 g=\left(\frac12-\evec\cdot\tvec\right)_+
 \quad\hbox{on }\{r>0\}.
\]
Since $2/p\geq1$, $g^{2/p}$ is a Lipschitz function of $\tvec$. Lemma~\ref{lem:extension} therefore gives $w=rg^{2/p}\in W^{1,p}_0(\Omega)$. By inequality \eqref{eq:cap-est} with $k=1/2$,
\begin{equation}\label{eq:half-cap}
 \int_\Omega |D\U|^{p-2}|\nabla(rg)|^2\,dx
 +\frac14\int_\Omega |D\U|^{p-2}r^2|D\tvec|^2\,dx
 \leq\Lambda\int_\Omega w^p\,dx.
\end{equation}
For \(p=2\), we have \(w=rg\), so this proves the assertion
with constant one and hence with the stated \(c_2\). We assume
\(1<p<2\) for the remainder of the proof.

\par Since $g\nabla r=\nabla(rg)-r\nabla g$, $|\nabla g|\leq|D\tvec|$ and $0\leq g\leq3/2$, we have
\[
 g^2|D\U|^2
 =g^2|\nabla r|^2+r^2g^2|D\tvec|^2
 \leq2|\nabla(rg)|^2+\frac{17}{4}r^2|D\tvec|^2.
\]
Multiplying by $|D\U|^{p-2}$, integrating, and using \eqref{eq:half-cap}, we see that
\begin{equation}\label{eq:weighted-gradient}
 \int_\Omega g^2|D\U|^p\,dx\leq19\Lambda\int_\Omega w^p\,dx.
\end{equation}
As $1<p<2$, H\"older's inequality with conjugate exponents $2/p$ and $2/(2-p)$ gives
\begin{align*}
 \int_\Omega r^pg^{2-p}|\nabla g|^p\,dx
 &=\int_\Omega
       \bigl(|D\U|^{p-2}r^2|\nabla g|^2\bigr)^{p/2}
       \bigl(g^2|D\U|^p\bigr)^{(2-p)/2}\,dx\\
 &\leq\left(\int_\Omega |D\U|^{p-2}r^2|\nabla g|^2\,dx\right)^{p/2}
       \left(\int_\Omega g^2|D\U|^p\,dx\right)^{(2-p)/2}\\
 &\leq4^{p/2}19^{(2-p)/2}\Lambda\int_\Omega w^p\,dx.
\end{align*}

\par Finally, expanding $\nabla w=g^{2/p}\nabla r+(2/p)rg^{(2-p)/p}\nabla g$ leads to
\begin{align*}
 \int_\Omega |\nabla w|^p\,dx
 &\leq2^{p-1}\int_\Omega g^2|\nabla r|^p\,dx
       +2^{p-1}\left(\frac2p\right)^p\int_\Omega r^pg^{2-p}|\nabla g|^p\,dx\\
 &\leq2^{p-1}\left[19+\left(\frac2p\right)^p4^{p/2}19^{(2-p)/2}\right]
       \Lambda\int_\Omega w^p\,dx.
\end{align*}
Since $(2/p)^p\leq4$, $2^{p-1}\leq2$, and
$4^{p/2}19^{(2-p)/2}\leq19$, the coefficient is at most
$2(19+4\cdot19)=190<200$. This proves \eqref{eq:subenergy}.
\end{proof}

\subsection{Scalar construction for \texorpdfstring{$p>2$}{p > 2}}\label{sec:sup}
In this case, we will use the first power of the cutoff.
\begin{proposition}\label{prop:super}
Let $p>2$ and define
\[
 w=r\left(\frac12-\evec\cdot\tvec\right)_+
 \quad\hbox{on }\{r>0\},
\]
with $w=0$ on $\{r=0\}$. Then $w\in W^{1,p}_0(\Omega)$ and
\begin{equation}\label{eq:superenergy}
  \int_\Omega |\nabla w|^p\,dx\leq c_p\Lambda\int_\Omega w^p\,dx,
\end{equation}
where $c_p=(8p)^p$.
\end{proposition}
\begin{proof}
Set
\[
 g=\left(\frac12-\evec\cdot\tvec\right)_+
 \quad\hbox{on }\{r>0\}.
\]
Lemma~\ref{lem:extension} gives $w=rg\in W^{1,p}_0(\Omega)$. On $\{r>0,\, \evec \cdot\tvec<1/4\}$, we have $g>1/4$ and $(1/4-\evec\cdot\tvec)_+\leq g$. Consequently,
\[
 \left(\frac14-\evec\cdot\tvec\right)_+^2\leq g^{2-p}g^p\le 4^{p-2}g^p
\]
on $\{r>0,\ \evec\cdot\tvec<1/4\}$. The inequality between the
first and last expressions holds throughout $\{r>0\}$, since the
first vanishes when $\evec\cdot\tvec\geq1/4$.
Combining this inequality with \eqref{eq:cap-est} applied with $k=1/4$ yields
\begin{equation}\label{eq:angular-mass}
 \int_\Omega |D\U|^{p-2}r^2|D\tvec|^2\,dx
 \leq16\Lambda\int_\Omega r^p\left(\frac14-\evec\cdot\tvec\right)_+^2\,dx
 \leq4^p\Lambda\int_\Omega w^p\,dx.
\end{equation}

\par Next substitute $\V=g^p  \U $ into \eqref{eq:weak} to get
\begin{equation}\label{eq:gtest}
 \int_\Omega g^p|D\U|^p\,dx
 +p\int_\Omega |D\U|^{p-2}rg^{p-1}\nabla r\cdot \nabla g\,dx
 =\Lambda\int_\Omega w^p\,dx.
\end{equation}
We note that $\V\in W^{1,p}_0(\Omega;\R^N)$  by Lemma~\ref{lem:extension}. Using $|\nabla g|\leq|D\tvec|$, $|\nabla r|\leq|D\U|$, and Young's inequality, we find
\begin{align*}
 p|D\U|^{p-2}rg^{p-1}|\nabla r\cdot\nabla g|
 &\leq(g|D\U|)^{p-1}(pr|D\tvec|)\\
 &\leq\frac{p-1}{p}g^p|D\U|^p+p^{p-1}r^p|D\tvec|^p\\
 &\leq\frac{p-1}{p}g^p|D\U|^p
       +p^{p-1}|D\U|^{p-2}r^2|D\tvec|^2.
\end{align*}
Here we used $r|D\tvec|\leq |D\U|$.
This bound along with \eqref{eq:gtest} gives
\begin{equation}\label{eq:gradientbound}
 \frac{1}{p}\int_\Omega g^p|D\U|^p\,dx
 \leq\Lambda\int_\Omega w^p\,dx
 +p^{p-1}\int_\Omega |D\U|^{p-2}r^2|D\tvec|^2\,dx.
\end{equation}

\par Also note that $r|\nabla g|\leq r|D\tvec|\leq|D\U|$ implies
\[
 r^p|\nabla g|^p\leq |D\U|^{p-2}r^2|D\tvec|^2.
\]
Combining this inequality with \eqref{eq:gradientbound} and \eqref{eq:angular-mass} leads to the desired estimate
\begin{align*}
 \int_\Omega |\nabla w|^p\,dx
 &\leq2^{p-1}\int_\Omega g^p|\nabla r|^p\,dx
       +2^{p-1}\int_\Omega r^p|\nabla g|^p\,dx\\
 &\leq2^{p-1}\int_\Omega g^p|D\U|^p \,dx
       +2^{p-1}
        \int_\Omega |D\U|^{p-2}r^2|D\tvec|^2\,dx\\
        &\leq 2^{p-1}\Bigl(p\Lambda\int_\Omega w^p\,dx +  p^p\int_\Omega |D\U|^{p-2}r^2|D\tvec|^2\,dx  \Bigr) + 2^{p-1} \int_\Omega |D\U|^{p-2}r^2|D\tvec|^2\,dx\\
        &\leq 2^{p-1}\Bigl(p + p^p4^p + 4^p\Bigr)\,\Lambda\int_\Omega w^p\,dx.
\end{align*}
Since $p+1\leq p^p$ for $p>2$, the last coefficient satisfies
\[
 2^{p-1}\bigl[p+4^p(p^p+1)\bigr]
 \leq2^{p-1}4^p(p+p^p+1)
 \leq(8p)^p.\qedhere
\]
\end{proof}

\subsection{The measure estimate}\label{sec:finish}
\begin{proof}[Proof of Proposition~\ref{prop:support}]
  Choose $w\in W^{1,p}_0(\Omega)$ constructed in Proposition~\ref{prop:sub} if $1<p\leq2$ or Proposition~\ref{prop:super} if $p>2$. If $w$ vanished identically, then $\evec\cdot\tvec\geq1/2$ almost everywhere on $\{r>0\}$, so
\[
 \evec\cdot\U\geq\frac12\,r\geq0.
\]
Since $\U\not\equiv0$, this projection is not identically zero. Proposition~\ref{prop:nonnegative-projection} implies that $\Lambda=\lambda_1$, which contradicts our hypothesis. It follows that $w\not\equiv0$.

\par By Propositions~\ref{prop:sub} and~\ref{prop:super},
\begin{equation}\label{eq:scalarbound}
 \int_\Omega |\nabla w|^p\,dx\leq c_p\Lambda\int_\Omega w^p\,dx.
\end{equation}
Moreover, the formula for $w$ implies
\[
 \{w>0\}=\left\{r>0,\ \evec\cdot\tvec<\frac12\right\}.
\]
H\"older's inequality, inequality \eqref{eq:Sobolev-Ineq}, and \eqref{eq:scalarbound} give
\begin{align*}
 \int_\Omega w^p\,dx
 &\leq |\{w>0\}|^{1-p/q}\|w\|_{L^q(\Omega)}^p\\
 &\leq S^p|\{w>0\}|^{1-p/q}\int_\Omega |\nabla w|^p\,dx\\
 &\leq S^pc_p\Lambda|\{w>0\}|^{1-p/q}\int_\Omega w^p\,dx.
\end{align*}
Since $w\not\equiv0$, we may cancel $\int_\Omega w^p\,dx$ and obtain inequality \eqref{eq:measure}.
\end{proof}

\subsection{The second eigenvalue}
\begin{proof}[Proof of Corollary~\ref{cor:second-eigenvalue}]
Define
\[
 \Lambda_2=\inf\big\{\Lambda>\lambda_1:
                  \Lambda\text{ is a vectorial eigenvalue}\big\}.
\]
The second scalar eigenvalue $\lambda_2>\lambda_1$ exists
\cite[Section~3]{JL2005} and is also a vectorial eigenvalue.
Thus the set defining the infimum is nonempty and $\Lambda_2\leq\lambda_2$.

\par Choose vectorial eigenvalues $\Lambda_k>\lambda_1$ such that
$\Lambda_k\to\Lambda_2$. According to Lemma~\ref{lem:closed-eigenvalue-set}, $\Lambda_2$
is a vectorial eigenvalue. Theorem~\ref{thm:isolation} gives
$\delta>0$ such that $\Lambda_k\geq\lambda_1+\delta$ for every $k$.
Passing to the limit yields $\Lambda_2\geq\lambda_1+\delta>\lambda_1$.
Thus $\Lambda_2$ belongs to the set defining the infimum and is its minimum.
\end{proof}


\section{An eigenfunction which is not scalar}\label{sec:radial}
For $p=2$, a nonsimple scalar eigenvalue gives vectorial eigenfunctions
which are not constant vector multiples of scalar functions. Indeed,
if $\phi$ and $\psi$ are linearly independent scalar eigenfunctions
with the same eigenvalue, then $(\phi,\psi)$ is a vectorial
eigenfunction. A representation $(\phi,\psi)=\cvec w$ would make
its components linearly dependent. We will construct examples of
this type for every $1<p<\infty$ on rotationally symmetric domains.

\par Let $n\geq2$, $N=n$, and suppose that
$\Omega\subset\R^n$ is a bounded domain which is rotationally
symmetric about the origin. This symmetry assumption implies that $\Omega$ is
either a ball, an annulus, or a punctured ball centered at the origin.
We seek eigenfunctions of the form
\begin{equation}\label{eq:radial-map}
 \U(x)=a(x)\frac{x}{|x|},\qquad x\in\Omega\setminus\{0\},
\end{equation}
where $a\in W^{1,p}_0(\Omega)$ is radial. The additional condition
$a/|x|\in L^p(\Omega)$ will ensure that this mapping belongs to
$W^{1,p}_0(\Omega;\R^n)$,
even when $0\in\Omega$.

\begin{theorem}\label{thm:radial}
For every $1<p<\infty$, there is a nonnegative radial function
$a\in W^{1,p}_0(\Omega)\setminus\{0\}$ with
$a/|x|\in L^p(\Omega)$ such that  $\U$ defined in \eqref{eq:radial-map} is an
eigenfunction with eigenvalue $\Lambda>\lambda_1$.
This eigenfunction cannot be written as $\U=\cvec w$ for
$\cvec\in\R^n$ and $w\in W^{1,p}_0(\Omega)$.
\end{theorem}
\begin{proof}
1. We will first minimize the quotient
\begin{equation}\label{eq:radial-quotient}
 J(a)=\frac{\displaystyle\int_\Omega
       \left(|\nabla a|^2+(n-1)\frac{a^2}{|x|^2}\right)^{p/2}\,dx}
      {\displaystyle\int_\Omega|a|^p\,dx}
\end{equation}
over the nonzero functions in
\[
 X=\left\{a\in W^{1,p}_0(\Omega):
          a\text{ is radial and }a/|x|\in L^p(\Omega)\right\}.
\]
Observe that this class contains nonzero smooth radial functions supported away
from the origin.

\par Choose a minimizing sequence $a_j\in X$ with
$\|a_j\|_{L^p(\Omega)}=1$. The values $J(a_j)$ bound both
$\|\nabla a_j\|_{L^p(\Omega)}^p$ and
$\|a_j/|x|\|_{L^p(\Omega)}^p$. It follows that there is a subsequence such that
\[
 a_j\rightharpoonup a\quad\text{in }W^{1,p}_0(\Omega),
 \quad a_j\to a\quad\text{in }L^p(\Omega),
 \quad \text{and}\quad  \frac{a_j}{|x|}\rightharpoonup\frac{a}{|x|}
              \quad\text{in }L^p(\Omega).
\]
Passing to a further subsequence, $a_j\to a$ almost everywhere in
$\Omega$, and hence $a_j/|x|\to a/|x|$ almost everywhere.
Since $(a_j/|x|)$ is bounded in $L^p(\Omega)$, its weak limit is
$a/|x|$. Radial symmetry passes to the limit,
so $a\in X$ and $\|a\|_{L^p(\Omega)}=1$.
Since the integrand in the numerator is convex in $(\nabla a,a/|x|)$,
weak lower semicontinuity shows that the function $a$ is a minimizer.
Replacing $a$ by $|a|$ leaves $J(a)$ unchanged, so we may
assume $a\geq0$. Set $$\Lambda=J(a).$$
\par\medskip
\par 2. Next, we will show that $\U$ defined in \eqref{eq:radial-map} belongs to $W^{1,p}_0(\Omega;\R^n)$. To this end, we consider
\[
 \U_\varepsilon(x)=a(x)\frac{x}{\sqrt{|x|^2+\varepsilon^2}}
\]
for $x\in \Omega$ and $\varepsilon>0$. It is plain to see that $ \U_\varepsilon\in W^{1,p}_0(\Omega;\R^n)$ and a routine argument gives  
$\U_\varepsilon\to\U$ in $W^{1,p}(\Omega;\R^n)$.
Thus $\U\in W^{1,p}_0(\Omega;\R^n)$. Its gradient satisfies
\begin{equation}\label{eq:radial-gradient}
 D\U=\evec_r\otimes\nabla a+
         \frac{a}{r}(I_n-\evec_r\otimes\evec_r),
 \quad\text{and}\quad 
 |D\U|^2=|\nabla a|^2+(n-1)\frac{a^2}{r^2}
\end{equation}
almost everywhere. Here  $r=|x|$, $\evec_r=x/r$, and  $I_n$ is the $n\times n$ identity matrix.
We also used that $\nabla a$ is parallel to $x$ since $a$ is radial. 
\par\medskip
\par 3. We claim that $\U$ is actually an eigenfunction.  Set 
$$
h=(|\nabla a|^2+(n-1)a^2/r^2)^{1/2}=|D\U|.
$$
Since $a$ minimizes $J$, the first variation of $J$ at $a$ vanishes. Thus
\begin{equation}\label{eq:radial-EL}
 \int_\Omega h^{p-2}
    \left(\nabla a\cdot\nabla b+(n-1)\frac{ab}{r^2}\right)\,dx
 =\Lambda\int_\Omega a^{p-1}b\,dx
\end{equation}
for every $b\in X$.
Let $\boldsymbol\psi\in C_c^\infty(\Omega;\R^n)$, extend it by zero to
$\R^n$. Define the specific radial test function 
\[
 b(x)=\fint_{S^{n-1}}
        \boldsymbol\psi(|x|\theta)\cdot\theta\,d\sigma(\theta)
\]
for $x\in\R^n$, where $\sigma$ is surface measure. Observe that $b(0)=0$,
 $b$ is Lipschitz, and $b$ has compact support in $\Omega$.
Thus $b/|x|$ is bounded and $b\in X$.

\par Differentiating $b$ leads to
\[
 \fint_{S^{n-1}}
       \theta\cdot D\boldsymbol\psi(r\theta)\theta\,d\sigma(\theta)
 =\evec_r\cdot\nabla b(x)
\]
for $x\in\Omega\setminus\{0\}$. The divergence theorem gives
\[
 \int_{B_r(0)}\diver\boldsymbol\psi(y)\,dy
 =r^{n-1}\int_{S^{n-1}}
       \boldsymbol\psi(r\theta)\cdot\theta\,d\sigma(\theta).
\]
Differentiating with respect to $r$ and dividing by
$r^{n-1}\sigma(S^{n-1})$ yields
\[
 \fint_{S^{n-1}}\diver\boldsymbol\psi(r\theta)\,d\sigma(\theta)
 =\frac{n-1}{r}b(x)
 +\fint_{S^{n-1}}
       \theta\cdot D\boldsymbol\psi(r\theta)\theta\,d\sigma(\theta).
\]
Rearranging gives
\[
 \fint_{S^{n-1}}
       (I_n-\theta\otimes\theta)\cdot
       D\boldsymbol\psi(r\theta)\,d\sigma(\theta)
 =\frac{n-1}{r}b(x).
\]

\par Consequently, \eqref{eq:radial-gradient} and radial symmetry imply
\[
 \fint_{S^{n-1}}D\U(r\theta)\cdot
        D\boldsymbol\psi(r\theta)\,d\sigma(\theta)
 =\nabla a(x)\cdot\nabla b(x)+(n-1)\frac{a(x)b(x)}{r^2}
\]
for almost every $x\in\Omega$.
Since $h$ is radial, integration in polar coordinates and
\eqref{eq:radial-EL} now yield
\begin{align*}
 \int_\Omega|D\U|^{p-2}D\U\cdot D\boldsymbol\psi\,dx
 &=\int_\Omega h^{p-2}
       \left(\nabla a\cdot\nabla b+(n-1)\frac{ab}{r^2}\right)\,dx\\
 &=\Lambda\int_\Omega a^{p-1}b\,dx\\
 &=\Lambda\int_\Omega|\U|^{p-2}\U\cdot\boldsymbol\psi\,dx.
\end{align*}
Density extends this identity to every test mapping
$\boldsymbol\psi\in W^{1,p}_0(\Omega;\R^n)$. Thus $\U$ is an eigenfunction with
eigenvalue $\Lambda$.
\par\medskip
\par 4. As $n\geq2$ and $a>0$ on a set of positive measure,
\[
 \Lambda=J(a)
 >\frac{\displaystyle\int_\Omega|\nabla a|^p\,dx}
       {\displaystyle\int_\Omega a^p\,dx}
 \geq\lambda_1.
\]
Finally, suppose $\U=\cvec w$ for some $\cvec\ne0$. At almost every
$x$ with $a(x)>0$, \eqref{eq:radial-map} gives
\[
 x=\frac{|x|w(x)}{a(x)}\cvec.
\]
Thus $\{a>0\}$ lies in the line spanned by $\cvec$, up to a null set.
This contradicts $|\{a>0\}|>0$, since a line has zero
$n$-dimensional measure when $n\geq2$.
\end{proof}

\section*{Use of artificial intelligence}
We used ChatGPT in developing the proof of Theorem~\ref{thm:isolation}. It initially provided a proof for \(C^{1,1}\) domains. Motivated by the scalar case, we sought to remove all boundary regularity assumptions. We proposed using scalar functions constructed from a vectorial eigenfunction to adapt the standard scalar isolation argument, and ChatGPT assisted in constructing functions with the required properties.

\end{document}